\documentclass[11pt,reqno,a4paper]{amsart}

\usepackage[T1]{fontenc}
\usepackage{lmodern}
\usepackage{microtype}
\usepackage{mathtools,amssymb}
\usepackage[width=154mm,height=235mm,centering,headsep=7mm]{geometry}
\usepackage{enumitem}
\usepackage{tikz}
\usepackage[hidelinks,unicode]{hyperref}
\usepackage{bookmark}
\hypersetup{
  pdftitle={The Erd\H{o}s--Gy\'arf\'as conjecture for graphs of large girth},
  pdfsubject={Consecutive even cycle lengths in graphs of minimum degree three},
  pdfkeywords={cycle lengths, girth, minimum degree, expansion},
  pdfdisplaydoctitle=true
}

\numberwithin{equation}{section}
\newtheorem{theorem}{Theorem}[section]
\newtheorem{lemma}[theorem]{Lemma}
\newtheorem{corollary}[theorem]{Corollary}
\theoremstyle{definition}
\newtheorem{definition}[theorem]{Definition}
\setlist[enumerate]{label=\textup{(\roman*)},leftmargin=2.25em,
  itemsep=.3\baselineskip,topsep=.35\baselineskip,parsep=0pt}
\newcommand{\defi}{\mathcal Z}
\newcommand{\lengths}{\mathcal L}
\newcommand{\e}{\mathrm e}
\newcommand{\floor}[1]{\lfloor #1\rfloor}
\newcommand{\ceil}[1]{\lceil #1\rceil}
\newcommand{\ball}{\mathcal B}
\DeclareMathOperator{\girth}{girth}
\DeclareMathOperator{\dist}{dist}
\newcommand{\articletitle}[2]{\href{https://doi.org/#1}{\emph{#2}}}
\newcommand{\partone}{\textup{(i)}}
\newcommand{\parttwo}{\textup{(ii)}}
\newcommand{\EG}{Erd\H{o}s--Gy\'arf\'as}
\title[Power-of-two cycles in graphs of large girth]%
  {The Erd\H{o}s--Gy\'arf\'as conjecture\\[2pt] for graphs of large girth}
\author{Fuhong Ma}
\thanks{Corresponding author. School of Mathematics and Statistics,
Shandong University of Technology, Zibo 255000, China.
Email: mafuhongsdnu@163.com}
\date{}
  

\begin{document}

\begin{abstract} Erd\H{o}s and Gy\'arf\'as asked whether every graph of minimum degree
at least three contains a cycle whose length is a power of two.
We prove that every graph of minimum degree at least three and
sufficiently large girth contains a cycle whose length is a power of two.
In fact, if such a graph has order \(n\) and girth \(g\), then for some
\(t\) with \(3g/10\le t\le\log n\) it contains a cycle of every even
length in \([t^9,t^{10}]\). This also gives a quantitative answer to a
question of Ma on consecutive even cycle lengths. 
\end{abstract}
\maketitle

\section{Introduction}\label{sec:intro}

How large must the minimum degree of a graph be to force a cycle
whose length is a power of two? An odd cycle shows that minimum
degree two does not suffice. Erd\H{o}s and Gy\'arf\'as conjectured
that minimum degree three already suffices \cite{Erdos,Salehi}.
For many years it was not known whether any fixed minimum degree
would suffice. Sudakov and Verstra\"ete \cite{SV}
showed that an \(n\)-vertex graph with no cycle of power-of-two length
has average degree at most \(\exp(O(\log^* n))\), where \(\log^*\)
denotes the iterated logarithm. Liu and Montgomery \cite{LM} proved
that the average degree of any such graph is bounded by an absolute
constant.

In this paper we prove the \EG\ conjecture for graphs of sufficiently
large girth.

\begin{theorem}\label{thm:eg}
There is an absolute integer \(g_0\) such that every graph of minimum
degree at least three and girth at least \(g_0\) contains a cycle of
length \(2^j\) for some integer \(j\ge 2\).
\end{theorem}

Thus every counterexample to the conjecture contains a cycle of
bounded length. In fact, we shall show in
Section~\ref{sec:consequences} that every \(n\)-vertex counterexample
contains \(\Omega(n/\log\log n)\) edge-disjoint cycles of bounded
length.

\subsection{Intervals of even cycle lengths}

Write \(\lengths(G)\) for the set of cycle lengths of a graph \(G\).
How much of \(\lengths(G)\) can we determine from the girth of \(G\)
if we assume only that its minimum degree is at least three?
Thomassen \cite[Theorem~5.3]{Thomassen} proved that, for each
positive integer \(k\), if the girth is sufficiently large in terms
of \(k\), then \(\lengths(G)\) contains an integer congruent to
\(2r\) modulo \(k\) for every integer \(r\).
Ma \cite[Section~3]{Ma} asked whether, under the same hypotheses,
\(\lengths(G)\) must contain \(k\) consecutive even integers.

How long an interval of consecutive even lengths would suffice for
Theorem~\ref{thm:eg}? For any fixed \(k\), the \(k\) even integers
immediately following \(2^j\) all lie below \(2^{j+1}\) for large
\(j\). Thus even an affirmative answer to Ma's question would
leave open where the interval lies. It would suffice to find an
interval whose right endpoint is at least twice its left endpoint.

Such intervals arise in the work of Liu and Montgomery.
They proved \cite[Theorem~1.1]{LM} that if \(G\) has sufficiently
large average degree \(d\), then, for some
\(\ell\ge d/(10\log^{12}d)\),
\[
              [(\log\ell)^8,\ell]\cap 2\mathbb Z
                    \subseteq\lengths(G).
\]
We prove the following interval theorem in which the ratio of the
endpoints tends to infinity with the girth, even when \(G\) is cubic.
Here and throughout, logarithms are natural unless a base is indicated.

\begin{theorem}\label{thm:interval}
Let \(G\) be a graph of order \(n\), minimum degree at least three and
girth \(g\ge g_0\). There is a real number \(t\) such that
\[
   \frac{3g}{10}\le t\le\log n
   \qquad\text{and}\qquad
   [t^9,t^{10}]\cap 2\mathbb Z\subseteq\lengths(G).
\]
\end{theorem}

To deduce Theorem~\ref{thm:eg}, take \(j=\ceil{\log_2(t^9)}\).
As \(t\ge 3g/10\), we may assume that \(t\ge2\), and hence
\[
                  t^9\le 2^j<2t^9\le t^{10}.
\]
Thus we obtain a cycle of power-of-two length less than
\(2(\log n)^9\). In fact, the interval contains at least
\(\floor{\log_2 t}\) distinct powers of two. The corresponding
cycles need not be disjoint.

More generally, let \(\sigma_1<\sigma_2<\cdots\) be a sequence of
positive even integers with \(\sigma_{i+1}\le\sigma_i^{10/9}\)
for all sufficiently large \(i\). Every graph of minimum degree at
least three and sufficiently large girth, depending on the sequence,
has a cycle of length \(\sigma_i\) for some \(i\). Indeed, take \(i\)
least with \(\sigma_i\ge t^9\). For \(g\) sufficiently large,
\(\sigma_i\le\sigma_{i-1}^{10/9}<t^{10}\).

Counting the even integers in the interval gives the following
quantitative answer to Ma's question.

\begin{corollary}\label{cor:ma}
There is an absolute constant \(C\) such that, for every positive
integer \(k\), every graph of minimum degree at least three and girth
at least \(Ck^{1/10}\) contains cycles of \(k\) consecutive even lengths.
\end{corollary}

\begin{proof}
Choose \(C\ge g_0\) sufficiently large. By
Theorem~\ref{thm:interval}, the number of consecutive even lengths
we obtain is at least
\[
   \frac{t^{10}-t^9}{2}-1
   \ge \frac{t^{10}}4
   \ge \frac14\left(\frac{3C}{10}\right)^{10}k\ge k. \qedhere
\]
\end{proof}

\subsection{Allowing vertices of degree less than three}

An obstacle to working with minimum degree three arises as soon as
we try to pass to a smaller graph. If \(G\) is connected and cubic,
then any subgraph of minimum degree three contains all three edges
incident with each of its vertices, and so must be \(G\) itself.
We shall need to pass to a subgraph with good expansion properties.
To do so, we allow some vertices to have degree less than three and
keep track of the total number of missing incidences.

For a graph \(G\), define its \emph{degree deficit} by
\[
               \defi(G)=\sum_{v\in V(G)}(3-d_G(v))_+,
               \qquad a_+=\max\{a,0\}.
\]
Put \(h(x)=1+\log\log(\e x)\) for \(x\ge1\). We prove the following
strengthening of Theorem~\ref{thm:interval}.

\begin{theorem}\label{thm:deficit}
There are absolute integers \(g_0\) and \(n_0\) with the following
property. Let \(G\) be a graph of order \(n\) and girth at least \(g\).
Suppose that one of the following conditions holds.
\begin{enumerate}
\item\label{it:fixed} \(g\ge g_0\) and \(\defi(G)\le n/(100h(n))\).
\item\label{it:linear} \(n\ge n_0\), \(g\ge5000\log\log n\) and
      \(\defi(G)\le n/200\).
\end{enumerate}
Then there is a real number \(t\) such that
\[
   \frac{3g}{10}\le t\le\log n
   \qquad\text{and}\qquad
   [t^9,t^{10}]\cap 2\mathbb Z\subseteq\lengths(G).
\]
In particular, in case~\parttwo\ we have \(t\ge1500\log\log n\).
\end{theorem}

Taking \(\defi(G)=0\) in part~\partone\ gives
Theorem~\ref{thm:interval}. To see the connection with short cycles,
suppose that \(G\) is a counterexample to the \EG\
conjecture. Deleting an edge increases the deficit by at most two.
Thus, by part~\partone, deleting \(n/(200h(n))\) or fewer edges
cannot destroy all cycles of length less than \(g_0\). Applying this
observation to the union of a maximal family of edge-disjoint short
cycles gives the bound stated at the beginning of the paper.

Why count the deficit at each vertex separately? Even at arbitrarily
large girth, an average degree arbitrarily close to three from below
does not suffice. Replace each edge of a graph \(J\) by a path of
length three, using distinct new internal vertices. Every cycle in
the resulting graph has length divisible by three, while its average
degree is
\[
                    \frac{6|E(J)|}{|V(J)|+2|E(J)|}.
\]
This tends to three as the average degree of \(J\) tends to infinity.
For completeness, to obtain such graphs \(J\) of girth at least
\(a\), fix an integer \(a\ge3\) and take a random graph on \(m\)
vertices with edge probability \(m^{-1+1/(2a)}\). The expected number
of edges has order \(m^{1+1/(2a)}\), whereas the expected number of
cycles of length less than \(a\) is \(O_a(m^{1/2})\). Choose a
realisation in which the difference is at least its expectation and
delete one edge from each such cycle.

\subsection{Outline of the proof}

We first choose a nonempty induced subgraph \(H\) of minimum order subject
to a bound on its degree deficit. This minimality gives expansion,
and the order \(N\) of \(H\) determines the interval in
Theorem~\ref{thm:deficit}. We take \(t=\log N\). The Moore bound
gives \(t\ge 3g/10\), although \(N\) may be much smaller than \(n\).
Only now do we fix an even integer \(P\in[t^9,t^{10}]\).

Our starting point is the method of Liu and Montgomery
\cite[Section~4]{LM} for adjusting the length of a path. If a path
traverses a short cycle between two almost opposite vertices, we can
change its length by taking the other arc. On a cycle of length
\(s\) we choose the two vertices at cyclic distance
\(\floor{(s-1)/2}\). Switching from the shorter arc to the longer
one then adds two edges if \(s\) is even and one if \(s\) is odd.
Thus two odd cycles serve the same purpose as one even cycle.

There remains a parity issue. Joining two paths through these short
cycles may give an odd cycle, and all our available changes might
be even. We therefore build three disjoint
paths, each of length slightly less than \(P/2\). We join their
initial vertices by one tree and their final vertices by another.
The trees are disjoint and meet the paths only at the specified
ends. Each pair of paths gives a cycle, and the three lengths sum
to an even number since each edge in their union occurs twice.
One cycle therefore has even length. We arrange that it falls short
of \(P\) by \(O(t^4)\) edges. As each step along a path adds only
\(O(t^4)\) edges and \(P\ge t^9\), each path uses \(\Omega(t^5)\)
short cycles. This leaves ample room to make up the difference in
steps of two.

The main difficulty is to make the connections. In a cubic graph,
a vertex on a chordless cycle has just one neighbour off the cycle.
A single earlier path through this neighbour can therefore prevent
us from using the vertex as an attachment. For each of the two
chosen vertices we protect a small connected set containing its
neighbour off the cycle. We also find a larger region in which that
neighbour can still reach many vertices after the earlier paths
have been removed. A connecting path may cross the
larger region provided it avoids the cycle and the protected sets
still needed. Section~\ref{sec:reduction}
shows how to use these properties, and Section~\ref{sec:attachments}
finds the two attachment vertices at the required distance.

When \(g\ge5000\log\log n\), we can take disjoint balls around
suitably chosen cycles as our regions. This gives
Theorem~\ref{thm:deficit}\,\parttwo\ in Section~\ref{sec:linear}.
For part~\partone, the girth may be fixed while the radii we need
grow with \(N\). We choose the regions one at a time. If \(W\) is
their union so far, deleting even one vertex of \(W\) may leave
arbitrarily many vertices of degree two. In
Section~\ref{sec:pruning} we mark vertices outside \(W\) and use
their neighbours in \(W\) as labels. By considering several
deletions together we can count a common label just once. This
allows us to find a short cycle in one subgraph and to use the
expansion of a slightly larger subgraph to attach paths to it.
Section~\ref{sec:local} constructs the protected sets and completes
the proof.

\smallskip
\noindent\emph{Conventions.}
Graphs are finite, simple and undirected, and nonempty in our main
results. Forests have infinite girth. We measure lengths in edges
and allow cycles to have chords.

\section{From local expansion to prescribed cycle lengths}
\label{sec:reduction}

For a graph \(J\) and \(X\subseteq V(J)\), write \(N_J(X)\) for the
set of vertices in \(V(J)\setminus X\) with a neighbour in \(X\).
Let \(e_J(X)=|E(J[X])|\), and let \(I_J(X)\) count the edges of \(J\)
with at least one end in \(X\), each edge counted once. We denote by
\(\ball_J(X,r)\) the set of vertices at distance at most \(r\) from
\(X\) in \(J\), writing \(\ball_J(v,r)\) for a single centre. Distances
between components are infinite. We write \(J-X\) for the induced
subgraph on \(V(J)\setminus X\).

\subsection{An expanding induced subgraph}
We use the following consequence of the irregular Moore bound of
Alon, Hoory and Linial \cite[Theorem~1]{AHL}. A graph \(J\) of
average degree \(d>2\) and girth at least \(a\) satisfies
\begin{equation}\label{eq:moore}
             |V(J)|\ge(d-1)^{\floor{(a-1)/2}}.
\end{equation}
We will use \eqref{eq:moore} in two ways. First, a graph on at most
\(\e^t\) vertices of average degree at least \(2.8\) has a cycle of
length at most \(t^2\) for large \(t\). Second, for sufficiently large
\(u\),
\begin{equation}\label{eq:sparse}
  \girth(J)\ge5000\log u,\quad |X|\le u^{34}
       \quad\Longrightarrow\quad e_J(X)\le1.01|X|.
\end{equation}
Indeed, otherwise \(J[X]\) has average degree greater than \(2.02\),
so \(\log |X|\ge(2500\log u-2)\log(1.02)>34\log u\).

Fix a graph \(G\) as in Theorem~\ref{thm:deficit}. Choose the function
\(f\) according to the hypothesis under consideration, setting
\[
 f(m)=
 \begin{cases}
    0.01/h(m) & \text{in case \partone},\\[2pt]
    0.005+0.005/\log(\e m)& \text{in case \parttwo}.
 \end{cases}
\]
Among the nonempty induced subgraphs \(H\) of \(G\) satisfying
\begin{equation}\label{eq:minimum}
                 \defi(H)\le Nf(N),\qquad N=|V(H)|,
\end{equation}
choose one of minimum order. The graph \(G\) itself is eligible.
Put \(t=\log N\). Since \(f(N)\le0.01\), the average degree of \(H\)
is at least \(2.99\). By \eqref{eq:moore},
\begin{equation}\label{eq:scale}
     \log n\ge t\ge\floor{(g-1)/2}\log(1.99)\ge 3g/10
\end{equation}
for large \(g\). In case~\parttwo\ this gives \(t\ge1500\log\log n\).
We may thus meet any fixed lower bounds on \(g\) and \(t\) by
choosing \(g_0\) and \(n_0\) sufficiently large. All asymptotic
estimates below are uniform as \(t\) tends to infinity, unless
another variable is specified.

\begin{lemma}\label{lem:expansion}
Put \(\alpha=10^{-4}/(1+t)^2\). For every nonempty \(X\subseteq V(H)\)
of size at most \(N/2\),
\[
                         |N_H(X)|\ge\alpha|X|.
\]
Moreover, \(I_H(X)>1.495|X|\) for every nonempty proper subset
\(X\) of \(V(H)\).
\end{lemma}

\begin{proof}
Write \(x=|X|\), \(Z=N_H(X)\) and \(z=|Z|\). For the first assertion
we may suppose that \(z<x/2\). Then \(x+z\le3N/4\), so both
\(H[X\cup Z]\) and \(H-X\) are proper nonempty induced subgraphs.
Each vertex outside \(Z\) retains all its neighbours in the one
subgraph containing it. A vertex of \(Z\) contributes at most six
to the sum of the two deficits. Minimality and the monotonicity of
\(f\) give
\begin{align*}
 6z &> (x+z)f(x+z)+(N-x)f(N-x)-Nf(N)\\
    &\ge x\bigl(f(3N/4)-f(N)\bigr).
\end{align*}
For \(3N/4\le m\le N\) we have
\[
        -f'(m)\ge \frac{0.005}{m(1+t)^2}.
\]
In case~\partone\ this follows from
\(-f'(m)=0.01/(m\log(\e m)h(m)^2)\) and \(h(N)^2\le 1+t\)
for large \(t\). In case~\parttwo\ it follows by differentiation.
Integration now gives \(6z>0.005x\log(4/3)/(1+t)^2\), as desired.

For the second assertion, let \(X\) be any nonempty proper subset.
Its contribution to \(\defi(H)\) is at least
\(3x-\sum_{v\in X}d_H(v)\). Deleting \(X\) increases the deficit
outside \(X\) by at most one for each edge leaving \(X\). Thus
\[
 3x-2I_H(X)\le\defi(H)-\defi(H-X)
       <Nf(N)-(N-x)f(N-x)\le0.01x.
\]
Here we used \eqref{eq:minimum} and minimality again.
\end{proof}

\subsection{Protecting the attachment vertices}
For the remainder of the proof set
\begin{equation}\label{eq:parameters}
        p=4\ceil{t^{10}},\qquad b=\ceil{t^{16}},\qquad M=\ceil{t^{31}}.
\end{equation}
We will use \(p\) cycles. Protecting sets of order \(b\) at their roots
costs \(O(pb)\) vertices. Once each of two roots can reach \(M\)
vertices, the expansion in Lemma~\ref{lem:expansion} suffices to
connect them, since \(\alpha M\) is much larger than \(pb\).

\begin{definition}\label{def:reservation}
A \emph{reserved cycle} in \(H\) consists of a set
\(S\subseteq V(H)\), called its region, and the following data.
\begin{enumerate}
\item A cycle \(C\) in \(H[S]\) of length \(s\le t^2\) has two
      distinguished vertices \(u_x,u_y\) at cyclic distance
      \(\floor{(s-1)/2}\).
\item Two disjoint sets \(D_x,D_y\subseteq S\setminus V(C)\), called
      buffers, each induce a connected graph and have at most \(2b\)
      vertices. They contain roots \(x\) and \(y\), respectively, with
      \(u_xx,u_yy\in E(H)\).
\item For either ordering \(z,z'\) of \(x,y\) and every
      \(F\subseteq V(H)\setminus D_z\) with \(|F|\le t^{15}\), put
      \(J_z=H[S\setminus(V(C)\cup D_{z'}\cup F)]\). Then
      \begin{equation}\label{eq:reach}
                   \bigl|\ball_{J_z}(z,t^2)\bigr|\ge M.
      \end{equation}
\end{enumerate}
\end{definition}

Condition~\eqref{eq:reach} permits \(F\) to meet the region of the
cycle. Thus a connecting path may pass through a region reserved
earlier, provided it avoids the cycle and the buffers needed later.

\begin{lemma}\label{lem:join}
Suppose that \(p\) reserved cycles have pairwise disjoint regions.
Choose two distinct buffers, with roots \(z_1,z_2\), and let \(F\)
be a set of at most \(t^{15}\) vertices disjoint from both buffers.
There is a \(z_1,z_2\)-path of length at most \(t^4\) avoiding \(F\),
all the reserved cycles and all other buffers.
\end{lemma}

\begin{proof}
Let \(T\) be the union of the forbidden sets. Then
\[
                   |T|\le t^{15}+pt^2+4pb\le t^{28}.
\]
By \eqref{eq:reach} and disjointness of the regions, each root
reaches at least \(M\) vertices within distance \(t^2\) in \(H-T\).
While a ball in \(H-T\) has size \(q\) with \(M\le q\le N/2\),
Lemma~\ref{lem:expansion} gives at least
\(\alpha q-t^{28}\ge\alpha q/2\) new vertices in the next step.
Each ball therefore exceeds \(N/2\) in at most
\[
   \ceil{t^2}+\left\lceil\frac{\log N}{\log(1+\alpha/2)}\right\rceil=O(t^3)
\]
steps from its root. The two balls intersect. The sum of their radii
is at most \(t^4\) for large \(t\), which proves the lemma.
\end{proof}

\subsection{Choosing the parity before adjusting the length}
The two arcs of a reserved cycle between its distinguished vertices
have lengths differing by one if the cycle is odd and by two if it
is even. We first use only the shorter arcs.

\begin{lemma}\label{lem:chains}
If \(H\) contains \(p\) reserved cycles with pairwise disjoint
regions, then \(H\) contains a cycle of every even length in
\([t^9,t^{10}]\).
\end{lemma}

\begin{proof}
Fix an even integer \(P\in[t^9,t^{10}]\) and set
\[
                    w=t^4+2,\qquad L=P/2-10w.
\]
Order the two distinguished vertices of each cycle as its entrance
and exit, and give their roots the same names. A chain starts with
the shorter arc of a fresh cycle, traversed from entrance to exit.
To append a fresh cycle, join the current exit root to its entrance
root by Lemma~\ref{lem:join}. Add the two attachment edges and
traverse the new shorter arc. This step adds at most \(w+t^2\le2w\)
edges.

Build three chains \(P_1,P_2,P_3\) successively, stopping each as
soon as its length reaches \(L\). At each join take \(F\) to consist
of the vertices on all earlier paths between roots. Both buffers
needed for the current join are untouched, since no earlier path
used either as an end and Lemma~\ref{lem:join} kept every other
buffer free. The paths avoid all reserved cycles. Thus the chains
are simple and pairwise vertex-disjoint.

Write \(\ell_i\) for the length of \(P_i\) and \(m_i\) for the number
of cycles it uses. Each cycle contributes at least one edge, and the
chain before its last step had length less than \(L\). Hence
\begin{equation}\label{eq:lengths}
       L\le\ell_i<L+2w,\qquad
       30w<\frac{L}{2w}\le m_i\le\ceil L\le P.
\end{equation}
The strict lower bound follows from \(P\ge t^9\) and \(w=O(t^4)\).
In particular \(3P\le p\), so we do not run out of cycles. Even
including the four further joins below, the paths between roots
together with the three initial vertices of the chains account for
at most
\[
                         (3P+4)(t^4+1)+3<t^{15}
\]
vertices. This verifies the bound on \(F\) at every step.

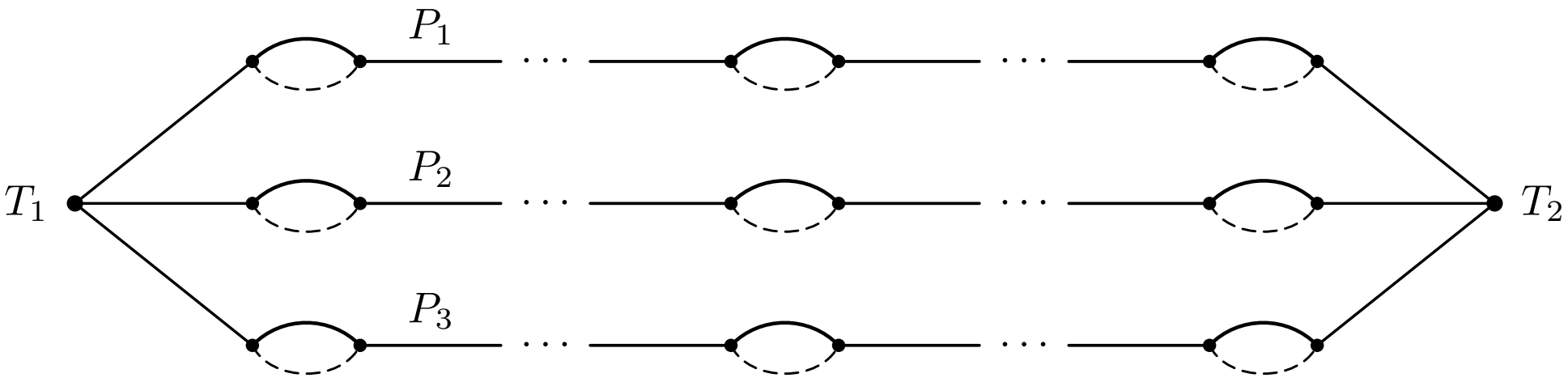
\begin{figure}[!b]
\centering
\begin{tikzpicture}[x=1cm,y=1cm,line cap=round,line join=round,
                    every node/.style={font=\small}]
  \foreach \y/\i in {1.16/1,0/2,-1.16/3}{
    \draw[line width=.65pt] (0,0)--(1.45,\y) (10.15,\y)--(11.6,0);
    \foreach \x in {1.45,5.36,9.27}{
      \draw[line width=.85pt] (\x,\y) to[out=46,in=134] (\x+.88,\y);
      \draw[densely dashed,line width=.55pt]
           (\x,\y) to[out=-64,in=-116] (\x+.88,\y);
      \fill (\x,\y) circle (1.55pt) (\x+.88,\y) circle (1.55pt);
    }
    \draw[line width=.7pt] (2.33,\y)--(3.48,\y)
      (4.21,\y)--(5.36,\y) (6.24,\y)--(7.39,\y) (8.12,\y)--(9.27,\y);
    \node at (3.845,\y) {\(\cdots\)};
    \node at (7.755,\y) {\(\cdots\)};
    \node[above] at (2.91,\y) {\(P_{\i}\)};
  }
  \fill (0,0) circle (1.9pt) (11.6,0) circle (1.9pt);
  \node[left] at (-.08,0) {\(T_1\)};
  \node[right] at (11.68,0) {\(T_2\)};
\end{tikzpicture}
\caption{The three chains and their joining trees, with paths in the
trees drawn as single edges. Each dashed arc can replace the solid
arc with the same ends. The two trees meet the chains only at the
six endpoints. The TikZ code was prepared with assistance from ChatGPT.}
\label{fig:chains}
\end{figure}

Let \(F_0\) be the union of the vertex sets of the paths between
roots used in the chains. Join the initial root of \(P_1\) to the
initial roots of \(P_2\) and \(P_3\), applying Lemma~\ref{lem:join}
twice with the \emph{same} set \(F_0\). The two paths may intersect.
Take a minimal subtree of their union containing the three roots and
add the three attachment edges. We obtain a tree \(T_1\) of at most
\(2t^4+3<2w\) edges, meeting the chains precisely at their initial
vertices, all leaves of \(T_1\). Construct \(T_2\) at the final
vertices in the same way, using \(F_0\cup V(T_1)\) for both joins.
The initial joins avoided the final buffers, so these applications
are legitimate. The two trees are disjoint.

For each pair \(i<j\), the chains \(P_i,P_j\) and the paths between
their ends in \(T_1,T_2\) form a simple cycle
(Figure~\ref{fig:chains}). The three cycle lengths have even sum.
Each chain occurs twice, and each tree edge separates either zero
or two of the three pairs of leaves. Some cycle therefore has even
length \(q\). By \eqref{eq:lengths},
\[
              P-20w=2L\le q<2(L+2w)+4w<P.
\]

Use just one of the two chains on this cycle. If it runs through
\(a\) even and \(c\) odd reserved cycles, then it admits
\(a+\floor{c/2}\) independent increases of two in its length. Indeed,
change arcs on one even cycle or on two odd cycles paired in advance.
By \eqref{eq:lengths}, \(a+\floor{c/2}\ge\floor{(a+c)/2}>10w\).
Make exactly \((P-q)/2\) of these changes. The replacement arcs
have pairwise disjoint interiors, and these interiors avoid all
connecting paths and both trees. This gives a simple cycle of
length \(P\).
\end{proof}

\section{Two attachments on a short cycle}\label{sec:attachments}

We next find the distinguished vertices and their roots. One reason
to allow marks in the following lemma is that a vertex of a cycle
may have lost its only neighbour off the cycle when we excluded an
earlier region.

Let \(Y\) be a graph and \(c\colon V(Y)\to\{0,1\}\). A vertex \(v\)
is \emph{marked} if \(c(v)=1\), and \(c(X)=\sum_{v\in X}c(v)\).
Suppose that distinct marked vertices are at distance at least
\(10^4\) in \(Y\). For every nonempty \(X\) inducing a connected
subgraph,
\begin{equation}\label{eq:marks}
                         c(X)\le1+0.0002|X|.
\end{equation}
To see this, traverse a spanning tree of \(Y[X]\) twice, once in
each direction on each edge. Between consecutive first visits to
marked vertices, the walk uses at least \(10^4\) edges. The entire
walk has length \(2(|X|-1)\).

\begin{lemma}\label{lem:ports}
Let \(Y,c\) be as above. Let \(C\) be a cycle in \(Y\) of sufficiently
large length \(s\) such that
\[
                    d_Y(v)+c(v)\ge3\qquad(v\in V(C)).
\]
Suppose \(m\ge s\), every set \(X\) of at most \(4m\) vertices spans
at most \(1.01|X|\) edges, and every nonempty \(X\) of at most \(2m\)
vertices satisfies
\begin{equation}\label{eq:incidence}
          2I_Y(X)+c(X)\ge2.98|X|,\qquad N_Y(X)\ne\varnothing.
\end{equation}
There is a set \(U\subseteq V(Y)\setminus V(C)\) of at most \(0.105s\)
vertices such that \(K=Y-(V(C)\cup U)\) satisfies
\begin{equation}\label{eq:quarter}
         |N_K(X)|\ge |X|/4 \qquad(X\subseteq V(K),\ |X|\le m).
\end{equation}
Moreover, for any \(r\ge0\) with \(4r+6<\girth(Y)\), there are vertices
\(u_x,u_y\) at cyclic distance \(\floor{(s-1)/2}\) on \(C\), with
neighbours \(x,y\), respectively, in \(K\) such that
\(\dist_K(x,y)>2r\).
\end{lemma}

\begin{proof}
Starting with \(Y-V(C)\), repeatedly delete any nonempty set of size
at most \(m\) whose external neighbourhood in the current graph has
size less than a quarter of its order. At any stage let \(U\) be
the union of the sets already deleted, and put
\[
      u=|U|,\qquad T=N_{Y-V(C)}(U),\qquad A=V(C)\cup U\cup T.
\]
Every vertex of \(T\) was counted in the external neighbourhood of
at least one deleted set at its deletion. Consequently \(|T|\le u/4\).

Suppose \(0<u\le2m\). Every component of \(Y[A]\) meets \(C\) or
\(T\). Otherwise its vertex set would lie in \(U\) and have no
neighbour in \(Y\) outside it, contrary to \eqref{eq:incidence}.
Since \(C\) is connected, \eqref{eq:marks} applied to the components
gives
\[
          c(U)\le 1+|T|+0.0002|A|
                \le 1+u/4+0.0002(s+1.25u).
\]
All edges incident with \(U\) lie in \(Y[A]\), and none is one of
the \(s\) edges of \(C\). As \(|A|\le s+1.25u\le4m\), we obtain
\begin{align*}
  1.49u &\le I_Y(U)+\tfrac12 c(U)\\
        &\le 1.01(s+1.25u)-s+\tfrac12 c(U).
\end{align*}
Substitution gives \(0.102375u\le0.0101s+1/2\), hence \(u\le0.105s\)
for large \(s\). This bound holds throughout the process. Indeed,
the first step to exceed \(0.105s\) would give \(u\le0.105s+m\le2m\),
a contradiction. The final graph \(K\) satisfies \eqref{eq:quarter}
by the stopping rule.

Write \(C=v_0v_1\cdots v_{s-1}v_0\), with indices taken modulo \(s\).
Call \(i\) good if \(v_i\) has a neighbour in \(K\), and for each
good \(i\) fix one such neighbour \(w_i\). If \(i\) is bad and
\(v_i\) is unmarked, then \(v_i\) is incident with a chord of \(C\)
or an edge to \(U\). Each edge of \(Y[V(C)\cup U]\) outside \(E(C)\)
accounts for at most two such positions. The number of bad positions
is thus at most
\[
       2\bigl(1.01(s+u)-s\bigr)+c(V(C))
       \le 0.2323s+1\le0.24s.
\]

Let \(a=\floor{(s-1)/2}\). At least \(0.52s\) indices \(i\) have
both \(i\) and \(i+a\) good. Two such indices must be consecutive,
say \(i\) and \(i+1\). Suppose that for each of them the corresponding
roots are at distance at most \(2r\) in \(K\). Starting at \(v_i\),
go via \(w_i\) and \(w_{i+a}\) to \(v_{i+a}\), traverse the edge
\(v_{i+a}v_{i+a+1}\), and return via \(w_{i+a+1}\) and \(w_{i+1}\)
to \(v_{i+1}\), using shortest paths in \(K\). This walk has length
at most \(4r+5\) and avoids \(v_iv_{i+1}\). Even if the paths in
\(K\) intersect, the walk contains a \(v_i,v_{i+1}\)-path avoiding
that edge. Restoring the edge gives a cycle of length at most \(4r+6\),
a contradiction. One of the two pairs therefore has the required
separation.
\end{proof}

\section{A linear allowance for the deficit}\label{sec:linear}

We first prove Theorem~\ref{thm:deficit}\,\parttwo. In this case
\(\girth(H)\ge5000\log\log n\ge5000\log t\). We show that even if
some vertices have very large degree, the union of the balls of
radius about \(500\log t\) around the cycles chosen so far covers
only a small fraction of \(H\).

\begin{lemma}\label{lem:far}
Put \(R_0=\ceil{500\log t}\). There are \(p\) cycles in \(H\), each
of length at most \(t^2\), at pairwise distance greater than \(R_0\)
in \(H\), such that every vertex on these cycles has degree at least
three in \(H\).
\end{lemma}

\begin{proof}
Suppose fewer than \(p\) cycles have been chosen and let \(A\) be
the union of their vertex sets. Then \(|A|\le pt^2\le t^{13}\).
Write \(B_j=\ball_H(A,j)\), taking \(B_j=\varnothing\) when \(A\)
is empty. For \(0\le j\le R_0+12\), breadth-first search from \(A\)
partitions \(B_j\) into trees of depth at most \(j\), one rooted at
each vertex of \(A\). There is no additional edge within a tree,
and there is at most one edge between any two trees. An extra edge
within a tree gives a cycle of length at most \(2j+1\). Two edges
between the same two trees, together with paths inside the trees,
give one of length at most \(4j+2\). Both bounds are less than
\(5000\log t\). Hence
\begin{equation}\label{eq:forest}
                        e_H(B_j)\le|B_j|+|A|^2.
\end{equation}

For \(j\le R_0+11\), every edge leaving \(B_j\) lies in \(H[B_{j+1}]\).
Using \eqref{eq:minimum} and \eqref{eq:forest}, we have
\begin{align*}
    3|B_j|-0.01N
     &\le\sum_{v\in B_j}d_H(v)
      \le e_H(B_j)+e_H(B_{j+1})\\
     &\le |B_j|+|B_{j+1}|+2|A|^2 .
\end{align*}
Starting with \(|B_{R_0+12}|\le N\) and applying this inequality
backwards eleven times gives
\[
 |B_{R_0+1}|\le 2^{-11}N+(1-2^{-11})(0.01N+2|A|^2)\le0.012N,
\]
since \(|A|^2\le t^{26}=o(N)\).

Delete \(B_{R_0}\) and all vertices of degree at most two in \(H\).
The first set is incident with at most \(e_H(B_{R_0+1})\) edges.
The second has size at most \(\defi(H)\) and is incident with at
most \(0.02N\) edges. The remaining graph therefore has at least
\[
        1.495N-(0.012N+|A|^2)-0.02N>1.46N
\]
edges, and its average degree exceeds \(2.8\). By \eqref{eq:moore}
it contains a cycle of length at most \(t^2\). This gives the next
cycle and proves the lemma by induction.
\end{proof}

A \emph{breadth-first prefix} of order \(b\) at a vertex consists
of the first \(b\) vertices of a breadth-first search from that
vertex. We allow the last level to be incomplete. The prefix contains
a shortest path to its centre from each of its vertices, since
parents precede children in the search.

\begin{proof}[Proof of Theorem~\ref{thm:deficit}\,\parttwo]
For each cycle \(C\) given by Lemma~\ref{lem:far} take as its region
\[
                   S=\ball_H(V(C),r+1),\qquad r=\ceil{200\log t}.
\]
These regions are disjoint since \(2(r+1)<R_0\). Apply
Lemma~\ref{lem:ports} to \(Y=H\) with no marks, \(m=M\) and this
value of \(r\). The edge bound follows from \eqref{eq:sparse} with
\(u=t\), since \(4M\le t^{34}\). Lemma~\ref{lem:expansion} gives
\eqref{eq:incidence}, as \(2M<N/2\), and \(4r+6<\girth(H)\).
We obtain a graph \(K\) and roots \(x,y\) with \(\dist_K(x,y)>2r\).

Take as buffers the breadth-first prefixes of order \(b\) at \(x,y\)
in \(K\). By \eqref{eq:quarter}, a ball grows by a factor at least
\(5/4\) while its order is at most \(M\). Thus each prefix has
radius at most \(r_1=\ceil{80\log t}\), since \((5/4)^{r_1}>b\).
The two buffers are disjoint and contained in \(S\setminus V(C)\).

Fix a root \(z\) and a set \(F\) as in Definition~\ref{def:reservation}.
Grow from the entire buffer \(D_z\) in \(K-F\) for at most
\(r_2=\ceil{100\log t}\) further steps. All vertices considered
are at distance at most \(r_1+r_2\le r\) from \(z\) in \(K\).
They lie in \(S\) and miss the opposite buffer. For \(b\le q<M\),
a reached set of size \(q\) gains at least
\[
                      q/4-t^{15}\ge q/5
\]
vertices at the next step. Since \(b(6/5)^{r_2}>M\), we reach at
least \(M\) vertices within \(r<t^2\) steps of \(z\). This proves
\eqref{eq:reach} for either root. Lemma~\ref{lem:chains} now gives
the required interval, with \(t\) as in \eqref{eq:scale}.
\end{proof}

\section{Finding a short cycle outside a prescribed set}
\label{sec:pruning}

We now work under hypothesis~\partone\ of Theorem~\ref{thm:deficit}.
In particular, \(H\) was chosen with \(f(m)=0.01/h(m)\). We will
choose the reserved cycles one at a time. At any step let \(W\)
be the union of the regions chosen so far. For the present section
\(W\) may be any subset of \(V(H)\) satisfying
\begin{equation}\label{eq:W}
                         |W|\le\exp\bigl(1000(\log t)^5\bigr).
\end{equation}
The first choice uses \(W=\varnothing\). All estimates in this
section hold uniformly over these sets \(W\).

We use two size thresholds
\begin{equation}\label{eq:AB}
         A=\ceil{(\log t)^8},\qquad
         B=\bigl\lceil\exp\bigl((\log t)^6\bigr)\bigr\rceil.
\end{equation}
We seek expansion for sets of size up to \(B\). The smaller threshold
\(A\) determines when we group deleted sets according to their
neighbours in \(W\). In particular,
\[
          M<B<N/4,\qquad |W|=o(B/h(B)),\qquad B=N^{o(1)}.
\]

\subsection{Accounting for neighbours in the excluded set}
Since \(g>20004\), any two distinct vertices of \(W\) are joined by
at most one path in \(H\) of length at most \(10002\). Two different
such paths would have a cycle of length at most \(20004\) in their
union. For each pair admitting such a path, choose one of the two
end edges of the path. Delete the chosen edges simultaneously and
call the resulting graph \(H'\). We have deleted at most \(|W|^2\)
edges, all incident with \(W\).

Each vertex \(v\) outside \(W\) has at most one neighbour in \(W\)
in \(H'\), since no short path between distinct vertices of \(W\)
survives. If \(v\) has such a neighbour, mark \(v\) and call that
neighbour its \emph{label}, denoted by \(\lambda(v)\). Set \(c(v)=1\)
at marked vertices and \(c(v)=0\) elsewhere. Two distinct marks
have distance at least \(10^4\) in \(H'-W\). Indeed, a shorter path,
together with the two edges to their labels, gives either a short
cycle if the labels agree, or a surviving path of length at most
\(10002\) between distinct vertices of \(W\) otherwise.

Keep the marks and labels fixed as we delete vertices from \(H'-W\).
For each remaining induced subgraph \(J\) put
\[
           D(J)=\sum_{v\in V(J)}(3-d_J(v)-c(v))_+.
\]
For \(v\notin W\) we have
\(d_{H'-W}(v)+c(v)=d_{H'}(v)\). Consequently
\begin{equation}\label{eq:initialD}
          D(H'-W)\le\defi(H')\le\defi(H)+2|W|^2.
\end{equation}
There is no factor involving the maximum degree. A mark contributes
only to this count. Every path constructed below uses actual edges.

\subsection{Pruning and the cost of several deletions}
Starting from any induced subgraph of \(H'-W\), repeatedly delete a
nonempty vertex set \(X\) of size \(x\le B\) if either of the following
inequalities fails in the current graph \(J\).
\begin{equation}\label{eq:prune}
       2I_J(X)+c(X)\ge2.98x,\qquad
       |N_J(X)|\ge\frac{x}{10^4\log(\e x)}.
\end{equation}
We call this process \emph{pruning}. The order of deletions is
arbitrary. For a deletion of \(X\) write
\(\Delta_X=D(J)-D(J-X)\). If the first inequality fails, then, as in
the proof of Lemma~\ref{lem:expansion},
\begin{equation}\label{eq:cheap}
              \Delta_X\ge3x-c(X)-2I_J(X)>0.02x.
\end{equation}
We use this estimate whenever both inequalities fail as well.

For every other deletion, record the set \(X\) together with
\[
  Z_X=N_J(X),\quad z_X=|Z_X|,\quad
  \Lambda_X=\{\lambda(v):v\in X,\ c(v)=1\},\quad
  d_X=\sum_{v\in X}(3-d_J(v)-c(v))_+ .
\]
All these quantities refer to the moment just before deleting \(X\).
Only vertices of \(Z_X\) can acquire additional deficit, so
\(\Delta_X\ge d_X-3z_X\). This quantity may be negative. The next
estimate allows us to combine records even if their deletions were
separated by other steps of the pruning process.

\begin{lemma}\label{lem:group}
Take a nonempty family \(\mathcal A\) of recorded deletions in one
pruning process. Put
\[
 u=\sum_{X\in\mathcal A}|X|,\qquad
 w=\sum_{X\in\mathcal A}z_X,\qquad
 \ell=\biggl|\bigcup_{X\in\mathcal A}\Lambda_X\biggr|.
\]
If \(u+w+\ell<N\), then
\begin{equation}\label{eq:group}
       \sum_{X\in\mathcal A}\Delta_X
             \ge \frac{0.01u}{h(u+w+\ell)}-6w-3\ell.
\end{equation}
\end{lemma}

\begin{proof}
Return to the original graph \(H\), and let
\[
        T=\bigcup_{X\in\mathcal A}(X\cup Z_X\cup\Lambda_X).
\]
The deleted sets are pairwise disjoint, so \(u\le |T|\le u+w+\ell<N\).
For each \(X\in\mathcal A\) and \(v\in X\), every neighbour of \(v\)
present at the deletion of \(X\) belongs to \(X\cup Z_X\). If \(v\)
is marked, then its label is an additional neighbour in \(H[T]\),
since vertices of \(W\) were absent at the deletion. Thus the
contribution of the vertices of \(X\) to \(\defi(H[T])\) is at most
\(d_X\). In particular a vertex deleted earlier and restored in
\(H[T]\) can only improve this estimate.

At most \(w+\ell\) vertices of \(T\) lie outside all the deleted sets
in \(\mathcal A\). Minimality of \(H\) gives
\[
 \frac{0.01u}{h(u+w+\ell)}
     \le \frac{0.01|T|}{h(|T|)}
     < \defi(H[T])
     \le \sum_{X\in\mathcal A}d_X+3(w+\ell).
\]
Summing \(\Delta_X\ge d_X-3z_X\) proves \eqref{eq:group}.
The external neighbourhoods need not be disjoint. Their sizes
enter \(w\) with multiplicity, whereas each label is counted only
once in \(\ell\).
\end{proof}

The grouping below adapts an idea from the proof of
Liu and Montgomery \cite[Lemma~3.5]{LM}, who group sets by their
size and their neighbourhood in an excluded set. Here the graph
changes after every deletion. Lemma~\ref{lem:group} lets us recover
a single induced subgraph to which minimality applies.

\begin{lemma}\label{lem:prune}
Let \(D_0\) be the deficit \(D\) at the start of one pruning process
and put
\[
            E=B+10^6 A^3(|W|+1)^A .
\]
At the end of the process the deficit is at most \(D_0+3E\), and
the number of vertices deleted is at most
\[
                   E+1000h(B)(D_0+3E).
\]
Moreover, \(E=\exp(O((\log t)^{13}))=N^{o(1)}\).
\end{lemma}

\begin{proof}
We partition the recorded deletions into groups. Each full group
will have total decrease at least \(0.001u/h(B)\), with \(u\) as
in Lemma~\ref{lem:group}. We bound the total size of all incomplete
groups separately.

\smallskip
\noindent\emph{Sets of order at most \(A\).}
Group together records with the same size \(x\) and the same label
set \(\Lambda_X\). Divide each class into groups of \(10^6x\) records,
leaving at most one incomplete group per class. In a full group,
\[
  u=10^6x^2,\qquad \ell\le x,\qquad
  w\le\frac{u}{10^4\log(\e x)},\qquad
  u+w+\ell\le3\cdot10^6x^2<N.
\]
We have \(h(x)\le\log(\e x)\le x\) and
\(h(3\cdot10^6x^2)\le4h(x)\). For the latter inequality use
\(\log(3\cdot10^6\e x^2)\le16\log(\e x)\) and \(1+\log16<4\).
By \eqref{eq:group}, the total decrease in this group is at least
\[
  \left(\frac{0.01}{4}-\frac{6}{10^4}-\frac{3}{10^6}\right)
           \frac{u}{h(x)}
      \ \ge\ \frac{0.001u}{h(B)}.
\]

\smallskip
\noindent\emph{Sets of order greater than \(A\).}
Take the remaining records in their original order, ending a group
as soon as the sum of the sizes reaches \(B\). For a full group,
\[
        B\le u\le2B,\qquad
        \ell\le|W|=o(B/h(B)),\qquad
        w\le\frac{u}{10^4\log(\e A)} .
\]
In particular \(u+w+\ell\le3B<N\). The choices in \eqref{eq:AB} give
\(h(3B)=6\log\log t+O(1)\) and
\(\log(\e A)=8\log\log t+O(1)\). Thus
\(h(3B)\le\min\{2h(B),\log(\e A)\}\) for large \(t\).
The decrease in \eqref{eq:group} is at least
\[
       \left(\frac{0.01}{2}-\frac{6}{10^4}-o(1)\right)
              \frac{u}{h(B)}
        \ \ge\ \frac{0.001u}{h(B)} .
\]

\smallskip
\noindent\emph{The incomplete groups.}
For each \(x\le A\) there are at most \((|W|+1)^A\) label sets.
Indeed, list the labels in a fixed order and pad the list to
length \(A\) with a blank symbol. An incomplete group of this size
accounts for at most \(10^6x^2\) vertices. The one possible
incomplete group of larger sets accounts for fewer than \(B\)
vertices. In total these groups contain at most
\[
             B+10^6(|W|+1)^A\sum_{x=1}^A x^2\le E
\]
deleted vertices. Their total decrease is at least \(-3E\), since
\(\Delta_X\ge-3z_X\ge-3|X|\) for every recorded deletion.

Let \(v\) be the total number of vertices deleted outside incomplete
groups, including the deletions covered by \eqref{eq:cheap}.
The decreases telescope when summed over the entire process.
The final deficit \(D_{\rm end}\) therefore satisfies
\[
            0\le D_{\rm end}\le D_0+3E-\frac{0.001v}{h(B)} .
\]
This proves both bounds. Finally \eqref{eq:W} gives
\(A\log(|W|+1)=O((\log t)^{13})=o(t)\), proving the estimate for \(E\).
\end{proof}

\subsection{Two successive subgraphs}
A shortest cycle in a pruned graph need not have the degree
condition of Lemma~\ref{lem:ports}. We remove all deficient vertices
simultaneously and look for a cycle in the graph that remains.
We need the girth \emph{before} this deletion to control small
sets at a scale determined by the cycle found \emph{afterwards}.

\begin{lemma}\label{lem:successive}
For each \(W\) satisfying \eqref{eq:W}, there exist an induced
subgraph \(Y\) of \(H-W\) and a cycle \(C\) of length \(s\) in \(Y\)
with the following properties.
\begin{enumerate}
\item Both inequalities in \eqref{eq:prune} hold in \(Y\) for every
      nonempty set of order at most \(B\).
\item \(g\le s\le t^2\) and \(\girth(Y)\ge5000\log s\).
\item \(d_Y(v)+c(v)\ge3\) for every \(v\in V(C)\).
\end{enumerate}
\end{lemma}

\begin{proof}
Set \(k_0=\ceil{\log\log t}\). Prune \(H'-W\) to obtain \(Y_0\).
For \(0\le i<k_0\), delete
\[
             L_i=\{v\in V(Y_i):d_{Y_i}(v)+c(v)<3\}
\]
in one step, then prune \(Y_i-L_i\) to obtain \(Y_{i+1}\).
All the \(Y_i\) are induced subgraphs of \(H-W\), since every edge
removed when forming \(H'\) was incident with \(W\).

Write \(D_i=D(Y_i)\). We have \(|L_i|\le D_i\), and every vertex
of \(L_i\) has ordinary degree at most two. The deletion of \(L_i\)
removes all the old deficit and creates at most \(2|L_i|\) units of
new deficit. From \eqref{eq:initialD} and Lemma~\ref{lem:prune},
\[
     D_0\le\defi(H)+2|W|^2+3E,\qquad D_{i+1}\le 2D_i+3E.
\]
Adding \(3E\) to both sides of the recurrence gives
\begin{equation}\label{eq:recurrence}
    D_i+3E\le 2^i\bigl(\defi(H)+2|W|^2+6E\bigr).
\end{equation}
The first pruning removes at most
\(E+1000h(B)(\defi(H)+2|W|^2+3E)\) vertices. At step \(i\)
the simultaneous deletion and subsequent pruning remove at most
\[
             D_i+E+1000h(B)(2D_i+3E)
\]
vertices. Summing the geometric bound \eqref{eq:recurrence} shows
that the total number removed from \(H'-W\) is
\begin{equation}\label{eq:vanish}
    O\!\left(h(B)2^{k_0}
      \left(\frac{N}{h(N)}+|W|^2+E\right)\right)=o(N).
\end{equation}
For the last equality, \(|W|^2+E=N^{o(1)}\) and
\[
       \frac{h(B)2^{k_0}}{h(N)}
        =O\!\left((\log\log t)(\log t)^{\log 2-1}\right)=o(1),
\]
since \(h(N)=1+\log(1+t)\).

In particular \(|V(Y_i)|=(1-o(1))N\) and \(D_i=o(N)\) for all \(i\).
Every component of \(Y_i\) has more than \(B\) vertices, by the
second inequality in \eqref{eq:prune}. Applying \eqref{eq:marks}
to each component gives
\[
          c(V(Y_i))\le(B^{-1}+0.0002)|V(Y_i)|.
\]
The ordinary average degree of \(Y_i\) is at least
\[
          3-\frac{D_i+c(V(Y_i))}{|V(Y_i)|}\ge2.9 .
\]
Thus \(s_i=\girth(Y_i)\) satisfies \(g\le s_i\le t^2\) by
\eqref{eq:moore}.

There must be an \(i<k_0\) with \(s_i\ge5000\log s_{i+1}\).
Otherwise, for every \(i<k_0\),
\[
                    s_{i+1}>\exp(s_i/5000)>s_i^4 ,
\]
where the second inequality holds for all \(s_i\ge g_0\) once
\(g_0\) is sufficiently large. This implies
\[
        \log s_{k_0}>4^{k_0}\log g
               \ge(\log t)^{\log 4}\log g>2\log t,
\]
contrary to \(s_{k_0}\le t^2\). Fix such an \(i\). Take \(Y=Y_i\)
and a shortest cycle \(C\) in \(Y_{i+1}\). It has length
\(s=s_{i+1}\), and every vertex of \(C\) was outside \(L_i\).
These are the required properties.
\end{proof}

For this \(Y,C\), apply Lemma~\ref{lem:ports} with
\(m=s^2\) and \(r=g/16\). Indeed, \(2s^2\le 2t^4\le B\),
\eqref{eq:sparse} applies with \(u=s\), and
\(4r+6<g\le\girth(Y)\). We obtain roots \(x,y\) at distance
greater than \(g/8\) in \(K=Y-(V(C)\cup U)\).
In addition to \eqref{eq:quarter}, we have, for \(1\le q=|X|\le B\)
and \(X\subseteq V(K)\),
\begin{equation}\label{eq:psi}
              |N_K(X)|\ge\psi(q),\qquad
              \psi(q)=\frac{q}{20000\log(\e q)}.
\end{equation}
For \(q\le s^2\) this follows from \eqref{eq:quarter}. For \(q>s^2\)
the second inequality in \eqref{eq:prune} gives at least \(2\psi(q)\)
neighbours in \(Y\), of which at most \(s+|U|\le1.105s\) are lost.
The function \(\psi\) is nondecreasing on \([1,\infty)\) and
\(\psi(s^2)\ge1.105s\) for sufficiently large \(s\). This proves
\eqref{eq:psi}. In particular, every component of \(K\) has more
than \(B\) vertices.

\section{Local expansion from two roots}\label{sec:local}

The lower bound \(g/8\) on the distance between the two roots can
be constant, while the radii needed for \eqref{eq:reach} grow with
\(t\). We first move one of the roots along a shortest path from
the pair. Choosing the path from the pair controls how many of its
vertices the search from the other root can encounter at each step.

We also need an upper bound on the order of the region, even when
degrees in \(K\) are unbounded. We achieve this by limiting the
number of neighbours examined at each vertex. We need only the expansion of \(K\) and the separation of its roots.

\begin{lemma}\label{lem:region}
Put \(R=\ceil{(\log t)^4}\). Suppose that \(K\) satisfies
\eqref{eq:psi} up to order \(B\) and that \(\dist_K(x,y)>g/8\).
There is a set \(S_0\subseteq V(K)\) with
\[
                 |S_0|\le 2(2M+1)^{8R+1}
\]
containing disjoint connected sets \(D_x,D_y\) of order at most
\(2b\), with \(x\in D_x\) and \(y\in D_y\). For either ordering
\(z,z'\) of \(x,y\), and every \(F\subseteq V(K)\setminus D_z\)
of size at most \(t^{15}\),
\begin{equation}\label{eq:localreach}
  \left|\ball_{K[S_0\setminus(D_{z'}\cup F)]}(z,7R+1)\right|\ge M .
\end{equation}
\end{lemma}

\begin{proof}
\emph{The search rule.}
At each vertex \(v\), choose a set \(\Gamma(v)\subseteq N_K(\{v\})\)
of size \(\min\{d_K(v),2M\}\). A step from \(v\) to \(w\) is
permitted if \(w\in\Gamma(v)\). The reverse step need not be permitted. All distances denoted by \(\dist_K\) are
ordinary undirected distances in \(K\). Define
\[
        \partial_\Gamma X=
            \biggl(\bigcup_{v\in X}\Gamma(v)\biggr)\setminus X .
\]
Call \(v\) high if \(d_K(v)\ge2M\). For \(1\le q=|X|\le M\),
\begin{equation}\label{eq:capped}
                      |\partial_\Gamma X|\ge\psi(q).
\end{equation}
Indeed, if \(X\) contains a high vertex, at least \(2M-q\ge M\)
of its chosen neighbours lie outside \(X\). Otherwise
\(\partial_\Gamma X=N_K(X)\), and we use \eqref{eq:psi}.

Let \(S_0\) consist of all vertices reachable from \(x\) or \(y\)
in at most \(8R\) permitted steps, including the roots themselves.
The bound on \(|S_0|\) follows by counting walks from the two roots,
with at most \(2M\) choices at each step. We fix \(S_0\) before
choosing the buffers or seeing \(F\).

\smallskip
\noindent\emph{Moving one root.}
If there is a high vertex at \(K\)-distance at most \(5R\) from
\(\{x,y\}\), take \(Q\) to be a shortest path from this set to a
nearest high vertex \(v\). This includes the possibility that \(Q\)
has length zero. Otherwise the ball of radius \(5R\) about the two
roots contains only vertices of degree less than \(2M\). Its order is
at most
\[
          2(2M+1)^{5R+1}=\exp(O((\log t)^5))<B.
\]
By \eqref{eq:psi}, it cannot contain an entire component. Hence
some vertex \(v\) is at distance exactly \(5R\) from the root set.
In this case take \(Q\) to be a shortest path from the set to \(v\).

Interchanging \(x\) and \(y\) if necessary, write
\(Q=v_0v_1\cdots v_d\), with \(v_0=x\) and \(v_d=v\).
All vertices preceding \(v\) on \(Q\) have degree less than \(2M\),
so all steps along \(Q\) from \(x\) are permitted. For every \(i\),
\begin{equation}\label{eq:dist}
     \dist_K(\{x,y\},v_i)=i,\qquad
     \dist_K(y,v_i)\ge i,\qquad
     \dist_K(y,v_i)>g/16.
\end{equation}
The first equality holds because any shorter prefix would give
a shorter walk from the set to \(v\). For the last inequality, a distance
of at most \(g/16\) would give
\(\dist_K(x,y)\le i+\dist_K(y,v_i)\le g/8\).

\smallskip
\noindent\emph{The buffer at \(y\).}
Use permitted steps in \(K-V(Q)\) to search from \(y\). Let \(q_j\)
be the number of vertices reached in at most \(j\) steps. Every
candidate for the next step lies within ordinary distance \(j+1\)
of \(y\) in \(K\). By \eqref{eq:dist}, at most \(j+2\) vertices of
\(Q\) lie in this ball, and none do when \(j+1\le g/16\). Therefore,
as long as \(q_j<b\), \eqref{eq:capped} gives
\begin{equation}\label{eq:lossQ}
 q_{j+1}-q_j\ge
 \begin{cases}
       \psi(q_j),&j+1\le g/16,\\
       \psi(q_j)-(j+2),&j+1>g/16 .
 \end{cases}
\end{equation}

The initial separation need only be an absolute constant. To see
this, fix an absolute integer \(j_0\) so large that
for every \(j\ge j_0\),
\begin{equation}\label{eq:bootstrap}
       \psi(j^3)/2\ge\max\{j+2,(j+1)^3-j^3\},
\end{equation}
and also
\[
       \left(1+\frac{1}{20000\log(\e j_0^3)}\right)^{j_0}
                         \ge j_0^3 .
\]
The first requirement follows from \(\psi(j^3)/j^2\to\infty\).
For the second, the logarithm of the left-hand side has order
\(j_0/\log j_0\), which exceeds \(3\log j_0\) for large \(j_0\). Take \(g_0>32j_0\).
For the first \(j_0\) steps no vertex of \(Q\) is encountered.
Until \(q_j\) reaches \(j_0^3\), the growth factor is at least
the base in the last display. Thus \(q_{j_0}\ge j_0^3\), unless
the search has already reached \(b\) vertices.

Inductively, if \(j\ge j_0\) and \(j^3\le q_j<b\), then
\eqref{eq:lossQ}, \eqref{eq:bootstrap} and monotonicity give
\[
    q_{j+1}-q_j\ge \psi(q_j)/2\ge (j+1)^3-j^3 .
\]
This maintains \(q_{j+1}\ge(j+1)^3\) and gives a growth factor
at least \(1+\eta\), where
\begin{equation}\label{eq:eta}
                    \eta=\frac{1}{40000\log(\e M)} .
\end{equation}
Since \(\log M/\log(1+\eta)=O((\log t)^2)=o(R)\), the search reaches
\(b\) vertices within \(R\) steps. Let \(A_y\) be a breadth-first
prefix of order \(b\) in this search, respecting the permitted steps,
and set \(D_y=A_y\). The search tree reaches every vertex of \(A_y\)
from \(y\) inside \(A_y\) in at most \(R\) steps.

\smallskip
\noindent\emph{The buffer at \(x\).}
If \(v\) is high, put \(D_x=V(Q)\). Otherwise \(d=5R\) and
\(\dist_K(v,y)\ge5R\). Starting at \(v\), use permitted steps in
\(K\) to obtain a breadth-first prefix \(A_x\) of order \(b\)
and radius at most \(R\). This time \eqref{eq:capped} gives the
growth factor \(1+\eta\) from the first step, with no loss to \(Q\).
Put \(D_x=V(Q)\cup A_x\). Since \(A_y\) avoids \(Q\) and
\(\dist_K(v,y)\ge5R\) in this latter case, the two buffers are
disjoint. Both are connected, lie in \(S_0\), and have size at most
\(b+5R+1\le2b\).

\begin{figure}[tbp]
\centering
\begin{tikzpicture}[x=1cm,y=1cm,line cap=round,line join=round,
                    every node/.style={font=\small}]
  \draw[thin,dashed] (2.15,-1.13) ellipse (1.77 and 1.01);
  \draw[thin,dashed] (9.8,1.13) ellipse (1.77 and 1.01);
  \draw[thick,fill=black!6] (2.15,-1.13) ellipse (.94 and .58);
  \draw[thick,fill=black!6] (9.8,1.13) ellipse (.94 and .58);
  \draw[line width=.9pt] (2.15,1.13) -- (9.8,1.13);
  \foreach \x in {2.15,3.425,4.70,5.975,7.25,8.525,9.8}
      \fill (\x,1.13) circle (1.7pt);
  \fill (2.15,-1.13) circle (1.7pt);
  \node[above] at (2.15,1.18) {\(x\)};
  \node[above] at (9.8,1.17) {\(v\)};
  \node[above=2pt] at (5.975,1.13) {\(Q\) of length \(5R\)};
  \node[above] at (2.15,-1.10) {\(y\)};
  \node[below] at (2.15,-1.17) {\(A_y\)};
  \node[below] at (9.8,1.09) {\(A_x\)};
  \node[anchor=west] at (4.25,-1.13) {\(\ball_K(y,2R)\)};
  \node[anchor=west] at (8.52,-.37) {\(\ball_K(v,2R)\)};
  \node at (5.98,.12) {\(\dist_K(y,v)\ge5R\)};
\end{tikzpicture}
\caption{The case in which \(Q\) has length \(5R\) and ends at a
vertex of degree less than \(2M\). The shaded sets are the two
prefixes. The dashed balls are disjoint. The search from \(y\) excludes \(Q\), which may enter the ball about \(y\).
The TikZ code was prepared with assistance from ChatGPT.}
\label{fig:roots}
\end{figure}
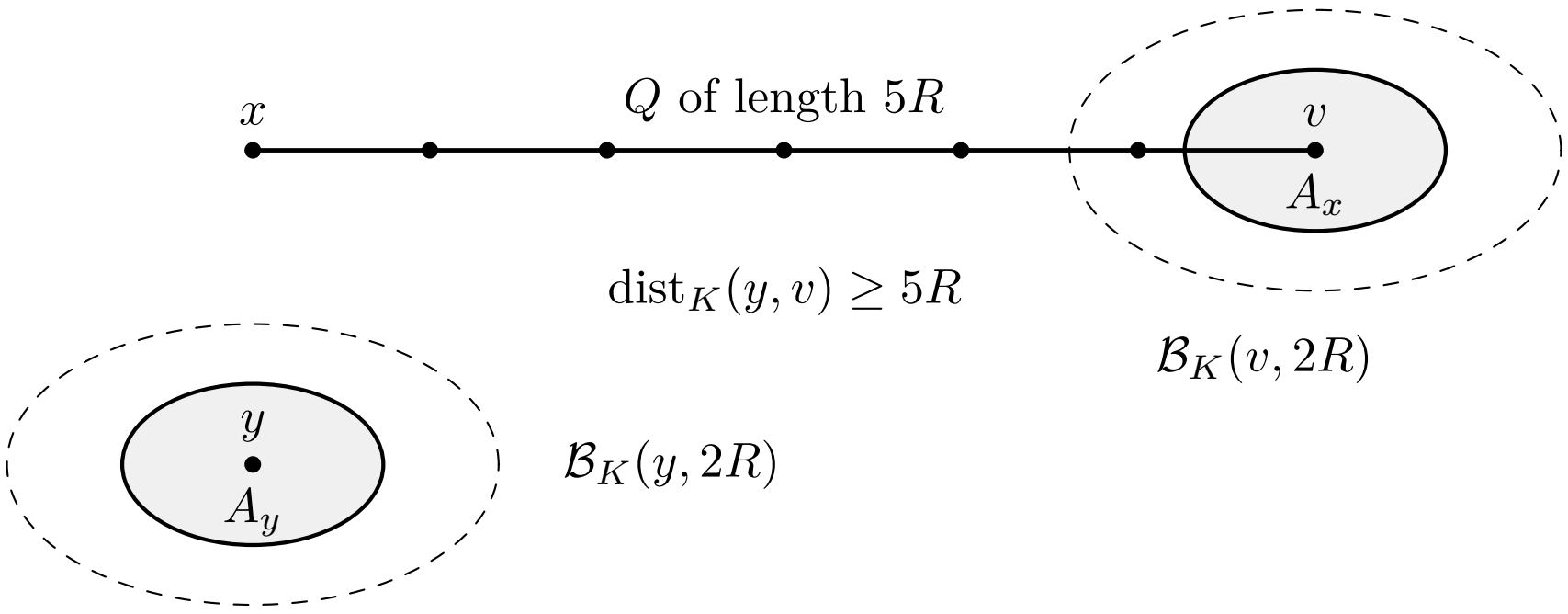

\smallskip
\noindent\emph{Growth after deleting \(F\).}
Fix a root \(z\), the other root \(z'\), and a set \(F\) as in the
lemma. If \(z=x\) and \(v\) is high, follow \(Q\) to \(v\).
Its \(2M\) chosen neighbours lie in \(S_0\), and at most \(2b+t^{15}\)
belong to \(D_y\cup F\). At least \(M\) are available, giving
\eqref{eq:localreach} within \(5R+1\) steps.

In all other cases we have a prefix \(A_z\) of size \(b\) whose
vertices we can reach from \(z\) inside \(D_z\) in at most \(6R\)
permitted steps. Start a search from all of \(A_z\), avoiding
\(D_{z'}\cup F\), and run it for at most \(R\) further steps.
Every candidate neighbour lies in \(S_0\), since reaching it takes
at most \(7R\) permitted steps from \(z\). When both prefixes are
present, these searches stay in the two disjoint balls
\(\ball_K(v,2R)\) and \(\ball_K(y,2R)\), respectively
(Figure~\ref{fig:roots}). In particular neither search can meet the
opposite prefix. The search from \(y\) may also lose vertices of \(Q\),
whether or not \(v\) is high.

While the reached set has order \(q\) between \(b\) and \(M-1\),
the number of new vertices is therefore at least
\[
            \psi(q)-t^{15}-(5R+1)\ge \eta q .
\]
Indeed, \(\psi(q)\ge2\eta q\) and
\(\eta b\ge t^{15}+5R+1\) for large \(t\).
As before, fewer than \(R\) steps suffice to reach \(M\) vertices.
Every permitted step traverses an edge of \(K\), proving
\eqref{eq:localreach}.
\end{proof}

\begin{proof}[Proof of Theorem~\ref{thm:deficit}\,\partone]
Begin with \(W=\varnothing\). Given \(W\) satisfying \eqref{eq:W},
apply Lemma~\ref{lem:successive} and then Lemma~\ref{lem:ports}
as at the end of Section~\ref{sec:pruning}. The resulting graph
\(K\) and roots \(x,y\) satisfy the hypotheses of
Lemma~\ref{lem:region}. Set
\[
                           S=V(C)\cup S_0 .
\]
The set \(S\) lies outside \(W\). Since \(7R+1\le t^2\),
\eqref{eq:localreach} implies \eqref{eq:reach}, using
\(F\cap V(K)\) in the local lemma. Thus \(C\) with region \(S\)
is a reserved cycle in \(H\).

Add \(S\) to \(W\) and start the next choice afresh in \(H\).
The temporary edge deletions, marks and labels are used only for
the choice at which they were defined. After at most \(p\) choices
the total size of all regions is bounded by
\[
            p\bigl(t^2+2(2M+1)^{8R+1}\bigr)
                    \le\exp\bigl(1000(\log t)^5\bigr).
\]
Indeed, \(\log(2M+1)\le32\log t\) and \(8R+1\le9(\log t)^4\) for
large \(t\). This verifies \eqref{eq:W} at every step. We obtain
\(p\) reserved cycles with pairwise disjoint regions. By
Lemma~\ref{lem:chains} every even integer in \([t^9,t^{10}]\)
belongs to \(\lengths(H)\subseteq\lengths(G)\), and
\eqref{eq:scale} gives the asserted bounds on \(t\).
\end{proof}

\section{Short cycles in a possible counterexample}\label{sec:consequences}

The short cycles in the following corollary may have repeated lengths.

\begin{corollary}\label{cor:packing}
Let \(G\) be an \(n\)-vertex graph of minimum degree at least three
containing no cycle of power-of-two length. Every edge set meeting
all cycles of length less than \(g_0\) has size greater than
\(n/(200h(n))\). In particular, \(G\) contains more than
\[
                         \frac{n}{200g_0h(n)}
\]
pairwise edge-disjoint cycles of length less than \(g_0\).

If \(n\ge n_0\), every edge set meeting all cycles of length less
than \(5000\log\log n\) has size greater than \(n/400\). In either
case, if \(G\) is cubic then the cycles in any edge-disjoint
family are vertex-disjoint.
\end{corollary}

\begin{proof}
Let \(T\subseteq E(G)\) meet every cycle of length less than \(a\).
The graph \(G-T\), with all vertices retained, has girth at least
\(a\) and satisfies \(\defi(G-T)\le2|T|\), since deleting an edge
increases the deficit by at most one at each end. Taking \(a=g_0\)
and applying Theorem~\ref{thm:deficit}\,\partone\ gives the first
bound on \(|T|\). Taking \(a=5000\log\log n\) and applying
part~\parttwo\ gives the second. In each case, equality or a smaller
value of \(|T|\) would force a power-of-two cycle in \(G-T\).

Let \(\mathcal C\) be an inclusion-maximal family of edge-disjoint
cycles of length less than \(g_0\). The union of their edge sets
meets all such cycles, so
\[
           g_0|\mathcal C|>
           \sum_{C\in\mathcal C}|E(C)|>\frac{n}{200h(n)} .
\]
Finally, two edge-disjoint cycles meeting at a vertex would use
four distinct edges incident with that vertex. This is impossible
in a cubic graph.
\end{proof}

The factor \(h(n)\) comes from the repeated deletions in \eqref{eq:vanish}.
Are there absolute constants \(\varepsilon>0\) and \(g_*\) such that
every nonempty graph \(G\) of girth at least \(g_*\) with
\(\defi(G)\le\varepsilon|V(G)|\) contains a cycle of power-of-two length?
An affirmative answer would force linearly many edge-disjoint cycles
of bounded length in any counterexample to the \EG\ conjecture.

\section*{Acknowledgment}
\textbf{} Fuhong Ma is supported by the National Natural Science Foundation of China (Grant number 12401458) and Natural Science Foundation of Shandong Province (Grant number ZR2024QA239).

\section*{Declaration of AI use}
OpenAI's ChatGPT, assisted in developing of the proof, including the search rule in
Lemma~\ref{lem:region}. It also assisted with the literature search,
the drafting and revision of the manuscript. The authors take full
responsibility for the manuscript.

\end{document}